\documentclass[11pt]{article}

\usepackage{amsmath,amssymb,amsthm,mathtools}
\usepackage{booktabs}
\usepackage{geometry}
\usepackage{lmodern}
\usepackage[T1]{fontenc}
\usepackage[utf8]{inputenc}

\numberwithin{equation}{section}

\newtheorem{theorem}{Theorem}[section]
\newtheorem{lemma}[theorem]{Lemma}

\allowdisplaybreaks

\begin{document}

\title{Local Morse data and the scalar curvature equation on whole space of lower dimensions}
\author{%
\textbf{Qianqiao Guo,${}^{1}$ Xiaorong Luo,${}^{2}$ and Li Ma${}^{3}$}\\[2mm]
{\footnotesize\itshape ${}^{1}$School of Mathematics and Statistics, Northwestern Polytechnical University, Xi'an 710129, China}\\
{\footnotesize\itshape ${}^{2}$Department of Mathematics, Shanxi Agricultural University, Taiyuan 030031, China}\\
{\footnotesize\itshape ${}^{3}$School of Mathematics and Physics, University of Science and Technology Beijing, Beijing 100083, China}\\[1mm]
{\footnotesize ${}^{1}$\texttt{gqianqiao@nwpu.edu.cn}\quad${}^{2}$\texttt{luoxr2020qf@163.com}\quad${}^{3}$\texttt{nuslma@126.com}}%
}

\date{}

\maketitle

\noindent\textbf{Abstract.}
We study the limitations of existence criteria based on the local behavior of a positive coefficient at finitely selected critical points of the critical scalar curvature equation. In dimensions three and four, we present a construction realizing arbitrary selected ordinary Morse polynomials by nonsolvable coefficients. In dimension five, we give a direct cap and neck ODE proof for a smooth antipodally even family with two nondegenerate global maxima and a low central set of critical points. Bianchi's symmetry theorem excludes non-axisymmetric solutions, and all Kazdan--Warner moments vanish with the constant positive weight. We then construct a solvable even coefficient agreeing with the nonsolvable coefficient on open neighborhoods of both maxima, and near any further prescribed finite set. The pair has the same full value range, the same maximizers, the same complete local germs there, and selected Morse polynomial $2$, but opposite solvability. The five-dimensional coefficients are Morse at the selected points, not at every critical point, and their quadratic expansions do not belong to the strict flatness range $\beta>n-2$.



\section{Introduction and main result}

\noindent

In this work we study if the local Morse data without uniform pinching constants is the prescribed scalar curvature of the scalar curvature equation on whole space of dimensions $n=3,4$, and $5$. As it is well-known, the Kazdan--Warner obstruction \cite{9} is used to obtain non-existence of positive solutions to the problem. Our intention to find datum, which are locally Morse data without uniform pinching constants, but Kazdan--Warner condition can not be used to detect the non-existence of the solutions for the scalar curvature equation on $\mathbb{R}^n$. Our main results are Theorem~\ref{thm:1.1} for dimensions three and four and Theorem~\ref{thm:1.2} for dimension $n=5$ below. Our results are motivated by the recent interesting work \cite{15}, where they have obtained existence theorems for Morse functions with the uniform pinching constants. Given a regular positive function $K$ on the space $\mathbb{R}^n$, $n\ge 3$. We use $\Delta=\operatorname{div}\nabla$. Consider the scalar curvature equation
\begin{equation}\label{eq:1.1}
-\Delta u=K(x)u^{\frac{n+2}{n-2}}\quad\text{in }\mathbb{R}^n,\qquad
u>0,\quad u\in D^{1,2}(\mathbb{R}^n),\quad n\ge 3.
\end{equation}
Here $D^{1,2}(\mathbb{R}^n)$ is the completion of $C_c^\infty(\mathbb{R}^n)$ in the norm $\|\nabla u\|_{L^2}$. The Kazdan--Warner moment or obstruction is the necessary condition for the existence of the finite energy positive solution that
\[
\int_{\mathbb{R}^n}X(K)u^{\frac{2n}{n-2}}\,dx=0
\]
for any conformal vector field $X$.

The local flatness condition on $K$ is usually used for the existence of solutions, which is about the expansion of $K$ at a critical point. A representative expansion at the critical point $P\in\mathbb{R}^n$ is
\begin{equation}\label{eq:1.2}
K(P+y)=K(P)+\sum_{j=1}^n a_j(P)|y_j|^{\beta_P}+R_P(y),\qquad n-2<\beta_P<n,
\end{equation}
with nonzero coefficients, nonzero coefficient sum, and differentiated smallness of the remainder. The completeness of the critical-point data is a substantive hypothesis. An arbitrary selection of points can omit exactly the contributions that restore the global index relation. The purpose of this paper is to quantify that obstruction: in dimensions three and four, every admissible selected ordinary Morse counting polynomial is compatible with nonsolvability, even if the unique global maximum is selected and the coefficient is arbitrarily close to a positive constant. The distinction between ordinary Morse expansions and \eqref{eq:1.2} is essential. A quadratic expansion has $\beta=2$, which lies in the strict interval $(n-2,n)$ when $n=3$, but equals its lower endpoint when $n=4$. Thus the dimension-four part of the main result is a theorem about ordinary Morse data at the borderline exponent. We do not assert that it settles the selected-point question in the strict flatness range $\beta>n-2$ in dimensions $n\ge 4$. For existence of finite energy positive solution to such equations, local flatness and Morse data enter this problem through concentration analysis and the topology of the variational functional; see Bahri--Coron \cite{1}, Li \cite{10,11}, and Jin--Li--Xiong \cite{8}. For the existence result without local flatness condition, but via the mountain pass lemma, one may see the work \cite{14}.

\subsection{Results in dimensions three and four}

\noindent

At a nondegenerate critical point of a smooth function $K$, we let $\operatorname{ind}_K(P)$ be the number of negative Hessian eigenvalues. Define
\[
\mu_K(P)=n-\operatorname{ind}_K(P),\qquad
C_-(K)=\{P\in\operatorname{Crit}(K):\Delta K(P)<0\}.
\]
For a finite subset $\mathcal{P}\subset C_-(K)$, put
\begin{equation}\label{eq:1.3}
\mathcal{M}_{K,\mathcal{P}}(T)=\sum_{P\in\mathcal{P}}T^{\mu_K(P)}.
\end{equation}
When $C_-(K)$ is finite, write $\mathcal{M}_-(K;T)=\mathcal{M}_{K,C_-(K)}(T)$. The same notation applies on the round sphere. At a critical point, a conformal coordinate change preserves the index and the Laplacian sign, so these definitions agree under stereographic projection. In dimension four, $\mathcal{M}_-(K;T)$ is a counting polynomial for coefficient critical points; it is not, by definition, a classification of all possible multi-point concentration configurations. Negative Hessian trace excludes index zero. If the selected set contains a nondegenerate global maximum, its constant coefficient is at least one. Accordingly, we define
\[
\mathfrak{P}_n=\Big\{\sum_{j=0}^{n-1}c_jT^j:\ c_j\in\mathbb{Z}_{\ge 0},\ c_0\ge 1\Big\}.
\]

Our main result is below, which concerns with the non-existence result of the problem \eqref{eq:1.1} in dimensions three and four.

\begin{theorem}\label{thm:1.1}
Let $n\in\{3,4\}$, let $\Pi(T)=\sum_{j=0}^{n-1}c_jT^j\in\mathfrak{P}_n$, and fix an integer
\begin{equation}\label{eq:1.4}
m\ge\max\{3,c_0-1,c_1,\ldots,c_{n-1}\}.
\end{equation}
There exist positive bounded functions $K_\nu\in C^\infty(\mathbb{R}^n)$, with $\inf K_\nu>0$, and finite sets $\mathcal{P}_\nu\subset C_-(K_\nu)$, such that:
\begin{enumerate}
\item[(i)] Equation \eqref{eq:1.1} with $K=K_\nu$ has no positive solution in $D^{1,2}(\mathbb{R}^n)$.
\item[(ii)] Every critical point of $K_\nu$ is nondegenerate and has nonzero Laplacian. There are exactly $4m+6$ critical points when $n=3$, and exactly $8m+2$ when $n=4$. The global maximum and minimum are unique, and the maximum belongs to $\mathcal{P}_\nu$.
\item[(iii)] At every $P\in\mathcal{P}_\nu$, an orthogonal Euclidean coordinate change gives
\begin{equation}\label{eq:1.5}
K_\nu(P+y)=K_\nu(P)+\sum_{j=1}^n a_j(P,\nu)y_j^2+R_{P,\nu}(y),
\end{equation}
where $a_j(P,\nu)\ne 0$, $\sum_j a_j(P,\nu)<0$, and $D^\ell R_{P,\nu}(y)=O(|y|^{3-\ell})$ for $\ell=0,1,2$.
\item[(iv)] The selected and complete polynomials are exactly
\begin{equation}\label{eq:1.6}
\mathcal{M}_{K_\nu,\mathcal{P}_\nu}(T)=\Pi(T),\qquad
\mathcal{M}_-(K_\nu;T)=1+m(1+T)\sum_{j=0}^{n-2}T^j.
\end{equation}
\item[(v)] The coefficients have smooth spherical compactifications $\kappa_\nu$ with
\[
\kappa_\nu\longrightarrow 1\quad\text{in }C^k(S^n)\ \text{ for every fixed }k\ge 0.
\]
\end{enumerate}
The projection point is regular for every $\kappa_\nu$; thus all critical points have finite Euclidean positions.
\end{theorem}

In particular, any fixed pinching bound $\max K/\min K<\rho$ with $\rho>1$ is satisfied eventually. No nonempty condition on the selected polynomial alone can therefore be a universal sufficient criterion in this class. For example, $\Pi(T)=2$ satisfies $\Pi(-1)\ne 1$ and cannot be written as $1+(1+T)Q(T)$, yet is realized by nonsolvable coefficients. The omitted points restore the complete polynomial in \eqref{eq:1.6}, whose value at $T=-1$ is $1$. This conclusion concerns arbitrary selection, not partial-count criteria with additional control of the omitted points.

\subsection{A five-dimensional comparison with identical local germs}

\noindent

The five-dimensional question has a stronger formulation than failure of a numerical pinching criterion. Can a nonsolvable coefficient satisfy all Kazdan--Warner moments, and can its local data at the selected maxima also occur for a solvable coefficient? The next result answers both questions for ordinary quadratic expansions.

\begin{theorem}\label{thm:1.2}
On $S^5$, fix antipodal points $P,-P$. There exist positive smooth antipodally even coefficients $\kappa_-$ and $\kappa_+$ with the following properties.
\begin{enumerate}
\item[(i)] Both coefficients have the same value range $[m,1]$ for some $m>0$. Their maximum is attained precisely at $P,-P$. These two points are nondegenerate maxima of index $5$.
\item[(ii)] The coefficients agree on open neighborhoods of both maxima. In geodesic normal coordinates they have the same expansion
\[
\kappa_\pm(\exp_P y)=1-b|y|^2+O(|y|^4),\qquad b>0,
\]
and likewise at $-P$. In fact their full local functions, not only these Taylor coefficients, agree. More generally, after fixing $\kappa_-$, one may prescribe any additional finite set $F$; $\kappa_+$ can be chosen to agree with $\kappa_-$ on neighborhoods of all points of $F$ as well.
\item[(iii)] For every conformal Killing field $X$ of the round sphere,
\begin{equation}\label{eq:1.7}
\int_{S^5}X(\kappa_-)\,dV_g=\int_{S^5}X(\kappa_+)\,dV_g=0.
\end{equation}
Thus the same strictly positive weight $w\equiv 1$ satisfies all Kazdan--Warner moments for both coefficients.
\item[(iv)] The equation
\[
\Big(-\Delta_g+\frac{15}{4}\Big)v=\kappa_- v^{7/3}
\]
has no positive solution, whereas the equation with $\kappa_+$ has a positive smooth solution.
\item[(v)] Choose a stereographic pole outside the two selected neighborhoods. The pullbacks $K_-,K_+$ on $\mathbb{R}^5$ have opposite positive $D^{1,2}$ solvability, agree near the two finite selected maxima, and both have selected Morse polynomial
\[
\mathcal{M}_{K_\pm,\mathcal{P}}(t)=2.
\]
\end{enumerate}
\end{theorem}

We remark that the non-existence part of Theorem~\ref{thm:1.2} is from the work \cite{4}. The five dimensional nonsolvability phenomenon has precedents in the work of Bianchi--Egnell \cite{3} and Chen--Lin \cite{6}; we distinguish that established mechanism from the local-completion comparison proved here. The nonsolvable coefficient has the explicit form \eqref{eq:7.22} after a rotation of the axis. Its nonsolvability is proved in Lemmas~\ref{lem:7.1}, \ref{lem:7.2}, and \ref{lem:7.3}; the solvable completion and the full proof of the theorem are given in Section~\ref{sec:8}. It has a degenerate critical band away from the two selected points. The theorem therefore imposes Morse nondegeneracy at the selected points, not at every critical point of the coefficient. The two equations cannot be distinguished by any condition depending only on the coefficient germs at the selected points and the abstract Kazdan--Warner moments. The full value range and the complete set of global maximizers do not distinguish them either. The rest of the coefficient, in particular the extent of the low-valued region, matters.

\subsection{Relation to existing results}

\noindent

The analytical inputs for Theorem~\ref{thm:1.1} are classical. Han--Li \cite{7} use compactness to construct positive nonsolvable coefficients satisfying the full Kazdan--Warner condition in low dimensions. Malchiodi--Mayer \cite{15}, Theorem 2 construct arbitrarily pinched nonsolvable Morse coefficients with prescribed Morse counts compatible with one local maximum and positive Laplacian at every other critical point. Our selected-polynomial formulation records both the selected data and the omitted contributions explicitly. Partial-count criteria such as \cite{2}, Theorems 1.2 and 4.1 include additional information about the omitted strata and are not contradicted by arbitrary selection. Positive double-peak nonsolvability beyond a direct Kazdan--Warner sign test is also an established phenomenon. The radial approach was developed by Bianchi--Egnell \cite{3}, and Bianchi \cite{4}, Theorem 1 supplied the symmetry result needed to exclude all solutions. His Theorem 2 also gives nonsolvability for double-peak radial profiles in an exponent range containing the quadratic case $n=5$, $\rho_1=\rho_2=2$. Chen--Lin \cite{6} extended the axisymmetric exponent range; the scalar case and its combination with Bianchi's theorem are described in \cite{12}, pp.~6--7. Related long-valley constructions for fully nonlinear curvature equations appear in \cite{12}, Section 7. We do not claim the first five-dimensional example of this phenomenon. For the explicit quadratic family used here, we give the scalar ODE proof rather than substitute $k=1$ into a theorem stated for $k\ge 2$. Its central estimate is the uniform cap expansion \eqref{eq:7.11}, including its positive correction constant. Lemma~\ref{lem:7.1} turns this expansion into an endpoint bound uniform over every possible positive initial amplitude. Lemma~\ref{lem:7.2} gives an explicit incompatibility of the two endpoint conditions across the positive valley. No Kazdan--Warner identity is used in that nonsolvability argument. The subsequent completion argument preserves the full local germs and produces the opposite solvability in Theorem~\ref{thm:1.2}. Note that the quadratic five-dimensional expansions have $\beta=2<3=n-2$. The strict-flatness question with $\beta>n-2$ remains separate. The plan of the paper is below. Sections 2 and 3 are preparation material for the proof of Theorem~\ref{thm:1.1} in dimensions three and four. In Section~5, we prove Theorem~\ref{thm:1.1}. Section~6 specifies the full moment condition. In Section~7 we start to prove the five-dimensional nonsolvability part of Theorem~\ref{thm:1.2}, and in Section~\ref{sec:8} we complete the remaining part of Theorem~\ref{thm:1.2}. We also prove the variational completion and the comparison theorem in Section~\ref{sec:8}.

\section{Classical analytic inputs}\label{sec:2}

\noindent

In this section, we fix some notations and introduce some previous results. Let $g$ be the round metric on $S^n$, and set
\[
p=\frac{n+2}{n-2},\qquad 2^*=\frac{2n}{n-2},\qquad
L_n=-\Delta_g+\frac{n(n-2)}{4}.
\]
We work with
\begin{equation}\label{eq:2.1}
L_n v=\kappa v^p\quad\text{on }S^n,\qquad v>0.
\end{equation}
The facts in this section are established analytic inputs, not additional results of this paper.

\subsection{Finite energy and conformal correspondence}

\noindent

Let $N=e_{n+1}$ and define
\begin{equation}\label{eq:2.2}
F(x)=\left(\frac{2x}{1+|x|^2},\frac{|x|^2-1}{1+|x|^2}\right),
\qquad
\Omega(x)=\frac{2}{1+|x|^2}.
\end{equation}
Then $F:\mathbb{R}^n\to S^n\setminus\{N\}$ satisfies $F^*g=\Omega^2dx^2$. Conformal covariance gives
\begin{equation}\label{eq:2.3}
K=\kappa\circ F,\qquad
u=\Omega^{(n-2)/2}v\circ F,\qquad
-\Delta u=\Omega^{(n+2)/2}(L_n v)\circ F.
\end{equation}
The corresponding identities are
\[
\int_{\mathbb{R}^n}|\nabla u|^2=\int_{S^n}\Big(|\nabla_g v|^2+\frac{n(n-2)}{4}v^2\Big)d\sigma,
\qquad
\int_{\mathbb{R}^n}|u|^{2^*}=\int_{S^n}|v|^{2^*}d\sigma.
\]
They extend by density to the relevant energy spaces. A point has zero $H^1$ capacity: a cutoff removing a cap of radius $\delta$ has squared gradient integral $O(\delta^{n-2})$. Thus a finite-energy Euclidean solution gives an $H^1$ solution of \eqref{eq:2.1} across the projection point, by testing with these cutoffs and using $\kappa v^p\in L^{2n/(n+2)}$. Writing $L_n v=Av$, where $A=\kappa v^{4/(n-2)}\in L^{n/2}$, the Br\'ezis--Kato iteration \cite{5} gives integrability to every finite power. Elliptic regularity and the strong maximum principle then give a positive smooth solution when $\kappa$ is smooth. For positive $C^2$ coefficients the same reasoning gives the classical regularity needed below. Conversely, a positive classical spherical solution gives a finite-energy Euclidean solution. At a finite critical point, the first-derivative terms in the Hessian chain rule vanish. The differential $dF$ is a positive scalar times an isometry, so nondegeneracy and index are preserved, and
\begin{equation}\label{eq:2.4}
\Delta K(x)=\Omega(x)^2(\Delta_g\kappa)(F(x))\quad\text{when }\nabla K(x)=0.
\end{equation}

\subsection{Kazdan--Warner identity and three-dimensional compactness}

\noindent

For $t(z)=z_{n+1}$ and $X=\nabla_g t$, the Kazdan--Warner identity \cite{9} states that every positive solution satisfies
\begin{equation}\label{eq:2.5}
\int_{S^n}X(\kappa)v^{2^*}\,d\sigma=0.
\end{equation}
In particular, $X(\kappa)\ge 0$ and $X(\kappa)\not\equiv 0$ imply nonsolvability. In dimension three we use Han--Li \cite{7}, Appendix, Theorem A. For a smooth convergent family $\kappa_\tau\to\kappa_0>0$, the condition
\begin{equation}\label{eq:2.6}
\min_{S^3}\big(|\nabla_g\kappa_0|+|\Delta_g\kappa_0|\big)>0
\end{equation}
ensures uniform compactness and positive lower bounds for positive solutions as $\tau\to 0$. Indeed, it implies a uniform bound $|\Delta_g\kappa_\tau|\ge d>0$ wherever $|\nabla_g\kappa_\tau|\le d$, while smooth convergence supplies the uniform $C^2$ bounds and second-derivative modulus in that theorem. Their scalar-curvature coefficient is $8\kappa_\tau$ in our normalization. Consequently, if $\kappa_0$ is nonsolvable and satisfies \eqref{eq:2.6}, then $\kappa_\tau$ is nonsolvable for all sufficiently small $\tau$. Otherwise a sequence of solutions would converge to a positive solution for $\kappa_0$.

\subsection{The four-dimensional interaction condition}

\noindent

In dimension four, condition \eqref{eq:2.6} alone is not the compactness input we use. For a positive $C^2$ coefficient $H$ and distinct points $P_1,\ldots,P_k\in C_-(H)$, define
\begin{equation}\label{eq:2.7}
M_{ij}(H)=
\begin{cases}
-\Delta_g H(P_i)/H(P_i)^2, & i=j,\\[2mm]
-\dfrac{24}{|P_i-P_j|^2\sqrt{H(P_i)H(P_j)}}, & i\ne j.
\end{cases}
\end{equation}
Here $|P_i-P_j|$ is chordal distance in $\mathbb{R}^5$. This is the matrix in Li \cite{11}, (0.7)--(0.8). Indeed, his Green function, normalized by averaged volume, is
\[
G_P(Q)=\frac{|S^4|}{2|S^3|}\frac{1}{|P-Q|^2},
\]
and its off-diagonal multiplier is $-48|S^3|/|S^4|$. Let $\mathcal{A}$ be the class of positive $C^2$ coefficients such that $\Delta_g H\ne 0$ at every critical point and the least eigenvalue of \eqref{eq:2.7} is nonzero for every distinct tuple of size $k\ge 2$. Li \cite{11}, Theorem 0.8(a) supplies uniform positive upper and lower bounds for solutions in a small $C^2$ neighborhood of each member of $\mathcal{A}$. His equation has coefficient $K/6$ on its right-hand side, so for $L_4v=Hv^3$ one applies his theorem to $K=6H$. Since $M(6H)=M(H)/6$, this changes neither membership in $\mathcal{A}$ nor the signs of the least eigenvalues. For a smooth convergent family, these bounds and elliptic estimates give convergence of a subsequence of positive solutions to a positive solution of the limiting equation. Thus nonsolvability persists along a sufficiently small smooth perturbation of a nonsolvable member of $\mathcal{A}$. The verification that our limiting coefficient belongs to $\mathcal{A}$ is part of the construction, not an assumed compactness hypothesis.

\section{Angular Morse functions in two and three dimensions}\label{sec:3}

\noindent

To prove Theorem~\ref{thm:1.1}, we need to use an angular function on $S^{n-1}$. We construct an angular function on $S^{n-1}$ with negative-Laplacian critical points of every nonzero Morse index. Its normal unfolding will then supply every shifted index needed in Theorem~\ref{thm:1.1}.

\begin{lemma}\label{lem:3.1}
For each integer $m\ge 3$, there are explicit smooth Morse functions $h_{2,m}$ on $S^2$ and $h_{3,m}$ on $S^3$ with the following properties.
\begin{enumerate}
\item[(a)] On $S^2\subset\mathbb{R}^3$, set
\begin{equation}\label{eq:3.1}
h_{2,m}(\xi)=-\xi_3^2+\frac{\operatorname{Re}\big((\xi_1+i\xi_2)^m\big)}{m(m+1)}.
\end{equation}
There are two index-zero points, $m$ index-one points, and $m$ index-two points. Their Laplacians are, respectively, $4,-1,-3$, and $-1\le h_{2,m}\le 1/[m(m+1)]$.
\item[(b)] On $S^3=\{(a,b)\in\mathbb{C}^2:|a|^2+|b|^2=1\}$, set
\begin{equation}\label{eq:3.2}
h_{3,m}(a,b)=-|b|^2+\frac{\operatorname{Re}(a^m)}{m(m+1)}
+\frac{5\operatorname{Re}(b^m)}{m(m+2)}.
\end{equation}
There are $m$ critical points of each index $0,1,2,3$. The Laplacian is positive at the index-zero points and negative at every other critical point. Moreover, $\|h_{3,m}\|_\infty\le 4/3$.
\end{enumerate}
In both cases the absolute Laplacian at every critical point is at least $1$. For $d=2,3$, the angular negative-Laplacian polynomial is
\begin{equation}\label{eq:3.3}
\sum_{\substack{Q\in\operatorname{Crit}(h_{d,m})\\ \Delta h_{d,m}(Q)<0}}
T^{d-\operatorname{ind}_{h_{d,m}}(Q)}
=m\sum_{j=0}^{d-1}T^j.
\end{equation}
\end{lemma}

\begin{proof}
For \eqref{eq:3.1}, away from the poles write
\[
\xi=\big(\sqrt{1-s^2}\cos\varphi,\sqrt{1-s^2}\sin\varphi,s\big).
\]
Then
\[
\partial_s h_{2,m}=-s\Big[2+\frac{(1-s^2)^{m/2-1}}{m+1}\cos(m\varphi)\Big].
\]
The bracket is positive. Every critical point away from the poles therefore has $s=0$ and $\sin(m\varphi)=0$. The coordinates are orthonormal at the equator, and the Hessian eigenvalues there are
\[
-2-\frac{\sigma}{m+1},\qquad -\frac{m\sigma}{m+1},\qquad
\sigma=\cos(m\varphi)\in\{-1,1\}.
\]
For $\sigma=1$ the index is two and the trace is $-3$; for $\sigma=-1$ the index is one and the trace is $-1$. Each family contains $m$ points. At either pole, $h_{2,m}=-1+|y|^2+O(|y|^3)$ in normal coordinates, so the Hessian is $2I$ and the trace is $4$. The range bound follows from $(1-s^2)^{m/2}\le 1-s^2$. For \eqref{eq:3.2}, let $A_m=\frac{1}{m(m+1)}$, $B_m=\frac{5}{m(m+2)}$. When $0<|b|^2<1$, write $a=\sqrt{1-s}\,e^{i\varphi}$ and $b=\sqrt{s}\,e^{i\vartheta}$. Then
\[
h_{3,m}=-s+A_m(1-s)^{m/2}\cos(m\varphi)+B_m s^{m/2}\cos(m\vartheta),
\]
and
\[
\partial_s h_{3,m}\le -1+\frac{1}{2(m+1)}+\frac{5}{2(m+2)}<0.
\]
Thus all critical points lie on the two circles $a=0$ or $b=0$. On $b=0$, the equation is $\sin(m\varphi)=0$. The coordinates $(\varphi,\operatorname{Re}b,\operatorname{Im}b)$ are orthonormal there. Expanding in these coordinates gives the three Hessian eigenvalues
\begin{equation}\label{eq:3.4}
-\frac{m\sigma}{m+1},\quad -2-\frac{\sigma}{m+1},\quad
-2-\frac{\sigma}{m+1},\qquad a^m=\sigma\in\{-1,1\}.
\end{equation}
Their sum is $-4-(m+2)\sigma/(m+1)<0$. The two signs give indices three and two, respectively. On $a=0$, the analogous eigenvalues are
\begin{equation}\label{eq:3.5}
-\frac{5m\sigma}{m+2},\quad 2-\frac{5\sigma}{m+2},\quad
2-\frac{5\sigma}{m+2},\qquad b^m=\sigma\in\{-1,1\}.
\end{equation}
Their sum is $4-5\sigma$. For $\sigma=1$ the index is one and the trace is $-1$; for $\sigma=-1$ the index is zero and the trace is $9$. All eigenvalues are nonzero since $m\ge 3$. Each of the four families has $m$ points. The transverse degree-$m$ terms do not affect these Hessians. Finally, $s^{m/2}\le s$ and $(1-s)^{m/2}\le 1-s$ imply $-1-B_m\le h_{3,m}\le A_m$, and $B_m\le 1/3$. The stated bounds and \eqref{eq:3.3} follow.
\end{proof}

\section{A nonsolvable suspension and its Morse unfolding}

\noindent

Fix $n\in\{3,4\}$ and $m$ as in \eqref{eq:1.4}, and put $h=h_{n-1,m}$. All choices other than the large constant $C$ and the unfolding parameter $\tau$ remain fixed.

\subsection{The limiting coefficient}

\noindent

Points of $S^n$ away from the poles can be written as
\[
z=\big(\sqrt{1-t^2}\,\theta,t\big),\qquad -1<t<1,\quad\theta\in S^{n-1},
\]
and the round metric is
\begin{equation}\label{eq:4.1}
g=\frac{dt^2}{1-t^2}+(1-t^2)g_{S^{n-1}}.
\end{equation}
Fix $b=1/8$ and even smooth cutoffs $0\le\psi,\eta\le 1$ satisfying
\begin{equation}\label{eq:4.2}
\psi=1\ \text{on }[-b,b],\quad \operatorname{supp}\psi\subset(-2b,2b),
\qquad
\eta=1\ \text{on }[-b/2,b/2],\quad \operatorname{supp}\eta\subset(-b,b).
\end{equation}
Set $L=\|h\|_\infty$, $A=\|\psi'\|_\infty$, and $B=\|\eta+t\eta'\|_\infty$. Here $1\le L\le 4/3$ and $B\ge 1$. Choose
\begin{equation}\label{eq:4.3}
0<\varepsilon<\min\Big\{\frac{1}{4L},\frac{3b^2}{2AL}\Big\}.
\end{equation}
For $C\ge 5$, define
\begin{equation}\label{eq:4.4}
H_{C,0}(z)=C+t^3+\varepsilon\psi(t)h(\theta),
\end{equation}
extending the angular term by zero near the poles. This is a smooth positive function, with $C-1\le H_{C,0}\le C+1$. Indeed, inside the support belt $|t^3+\varepsilon\psi h|\le(2b)^3+\varepsilon L<1$, and outside it the function equals $C+t^3$. At fixed $\theta$, $\partial_t H_{C,0}=3t^2+\varepsilon\psi'(t)h(\theta)\ge 0$. If $\psi'\ne 0$, then $|t|\ge b$ and $3t^2-\varepsilon AL>0$; elsewhere the derivative is $3t^2$. It is strictly positive for $t\ne 0$. For $X=\nabla t$ we consequently have
\[
X(H_{C,0})=(1-t^2)\partial_t H_{C,0}\ge 0,\qquad X(H_{C,0})\not\equiv 0.
\]
The Kazdan--Warner identity \eqref{eq:2.5} excludes positive solutions with coefficient $H_{C,0}$. The complete critical set of $H_{C,0}$ consists of the poles $N,S$ and the points $(Q,0)$ with $Q\in\operatorname{Crit}(h)$. At $N,S$ the Hessians are $-3g,3g$, respectively. At $(Q,0)$ the normal eigenvalue is zero and the angular eigenvalues are those of $\varepsilon\operatorname{Hess}h(Q)$. Therefore
\begin{equation}\label{eq:4.5}
\Delta H_{C,0}(N)=-3n,\qquad
\Delta H_{C,0}(S)=3n,\qquad
\Delta H_{C,0}(Q,0)=\varepsilon\Delta h(Q)\ne 0.
\end{equation}
Although the equatorial Hessians are degenerate, their traces are nonzero.

\subsection{Verification of compactness in each dimension}

\noindent

For $n=3$, the continuous function $|\nabla H_{C,0}|+|\Delta H_{C,0}|$ is positive everywhere by \eqref{eq:4.5}. Its minimum on the compact sphere is positive, giving \eqref{eq:2.6}. For $n=4$, we verify the additional matrix condition. At a negative-Laplacian critical point, $0<-\Delta H_{C,0}\le 12$. For the poles this follows from \eqref{eq:4.5}; for the angular points it follows from \eqref{eq:3.4}--\eqref{eq:3.5} and $\varepsilon<1/4$. For every distinct negative-Laplacian pair,
\begin{equation}\label{eq:4.6}
0<M_{ii}\le\frac{12}{(C-1)^2}<\frac{6}{C+1}\le |M_{ij}|,\qquad C\ge 5.
\end{equation}
The last bound uses $|P_i-P_j|\le 2$ in \eqref{eq:2.7}. For any tuple of at least two points, testing its matrix on $(e_i+e_j)/\sqrt{2}$ yields
\[
\lambda_{\min}(M)\le\frac{M_{ii}+M_{jj}}{2}+M_{ij}
\le\frac{12}{(C-1)^2}-\frac{6}{C+1}<0.
\]
Thus every such least eigenvalue is nonzero. Together with \eqref{eq:4.5}, this proves $H_{C,0}\in\mathcal{A}$. This check treats all tuple sizes at once and does not require nonvanishing of the other eigenvalues.

\subsection{Persistence of nonsolvability and critical-point splitting}

\noindent

Set
\begin{equation}\label{eq:4.7}
H_{C,\tau}=H_{C,0}-\tau t\eta(t),\qquad \tau>0.
\end{equation}
For each fixed $C\ge 5$, this family converges smoothly to $H_{C,0}$. The preceding verification and the compactness inputs of Section~\ref{sec:2} imply that there is $\tau_0(C)>0$ such that
\begin{equation}\label{eq:4.8}
L_n v=H_{C,\tau}v^p,\qquad v>0,
\end{equation}
is nonsolvable whenever $0<\tau<\tau_0(C)$. To justify this use of compactness explicitly, a contrary sequence $\tau_j\downarrow 0$ would give solutions uniformly bounded above and away from zero. Elliptic estimates for this fixed smooth family give a subsequence converging to a positive solution for $H_{C,0}$, contrary to \eqref{eq:2.5}. No uniform lower bound for $\tau_0(C)$ as $C\to\infty$ is needed. Choose
\begin{equation}\label{eq:4.9}
0<\tau<\min\Big\{\tau_0(C),\frac{1}{4},\frac{3b^2}{8B},\frac{\varepsilon^2}{48}\Big\},
\qquad r=\sqrt{\tau/3}.
\end{equation}
Then $r<\varepsilon/12<b/2$. In $|t|<b/2$ the coefficient is $C+t^3-\tau t+\varepsilon h(\theta)$, so its critical equations are $3t^2=\tau$, $\nabla h(\theta)=0$. The critical points in that region are exactly $(Q,-r),(Q,r)$, with $Q\in\operatorname{Crit}(h)$. On $b/2\le |t|\le b$,
\[
\partial_t H_{C,\tau}\ge\frac{3b^2}{4}-\tau B>0.
\]
For $|t|\ge b$ the unfolding term vanishes and the positivity argument for $H_{C,0}$ applies. There are therefore no other critical points except the two poles. If $\lambda_1(Q),\ldots,\lambda_{n-1}(Q)$ are the angular Hessian eigenvalues, the full Hessian eigenvalues at $(Q,t)$, $t=\pm r$, are exactly
\begin{equation}\label{eq:4.10}
\frac{\varepsilon\lambda_1(Q)}{1-r^2},\ldots,
\frac{\varepsilon\lambda_{n-1}(Q)}{1-r^2},\quad 6t(1-r^2).
\end{equation}
At a critical point the connection terms multiply zero first derivatives, the mixed coordinate derivatives vanish, and \eqref{eq:4.1} gives the displayed factors. Every eigenvalue is nonzero. Also $6r<\varepsilon/2$ and $|\Delta h(Q)|\ge 1$, so
\begin{equation}\label{eq:4.11}
\operatorname{sgn}\Delta H_{C,\tau}(Q,\pm r)=\operatorname{sgn}\Delta h(Q).
\end{equation}
Writing $j(Q)=\operatorname{ind}_h(Q)$, we obtain
\begin{equation}\label{eq:4.12}
\operatorname{ind}_{H_{C,\tau}}(Q,-r)=j(Q)+1,\qquad
\operatorname{ind}_{H_{C,\tau}}(Q,r)=j(Q).
\end{equation}
The poles remain the unique global extrema. Inside the support belt,
\[
|H_{C,\tau}-C|\le(2b)^3+\varepsilon L+\tau b<1,
\]
and outside it $H_{C,\tau}=C+t^3$. Consequently
\begin{equation}\label{eq:4.13}
\max H_{C,\tau}=C+1,\qquad \min H_{C,\tau}=C-1.
\end{equation}
For later comparison with the four-dimensional existence criterion, the interaction estimate also holds for these unfolded coefficients. Indeed, the critical traces of $h_{3,m}$ have absolute value at most $9$. By \eqref{eq:4.10} and $r<\varepsilon/12<1/48$, the absolute trace at an angular critical point is at most $9\varepsilon/(1-r^2)+6r<12$, while the north-pole trace is $-12$. Together with \eqref{eq:4.13}, this gives \eqref{eq:4.6} for $H_{C,\tau}$ itself. Every interaction matrix of size at least two therefore has negative least eigenvalue, also after the unfolding.

\section{Proof of Theorem~\ref{thm:1.1}}\label{sec:5}

\noindent

We now prove Theorem~\ref{thm:1.1}. The proof is divided into two steps.

\subsection{Step 1: Selected, complete, and omitted Morse data}
\noindent

Each negative-Laplacian angular point of index $j$ produces shifted exponents $(n-1)-j$ and $n-j$ by \eqref{eq:4.12}. It therefore multiplies its angular contribution by $(1+T)$. The north pole contributes $1$, and the positive-Laplacian angular points and south pole do not contribute. Lemma~\ref{lem:3.1} gives
\begin{equation}\label{eq:5.1}
\mathcal{M}_-(H_{C,\tau};T)=1+(1+T)\mathcal{M}_-(h;T)
=1+m(1+T)\sum_{j=0}^{n-2}T^j.
\end{equation}
In particular,
\[
\mathcal{M}_-(H_{C,\tau};T)=
\begin{cases}
(m+1)+2mT+mT^2, & n=3,\\
(m+1)+2mT+2mT^2+mT^3, & n=4.
\end{cases}
\]
To realize $\Pi$, select the north pole and $c_0-1$ points $(Q,-r)$ with angular index $n-1$. For each $1\le k\le n-1$, select $c_k$ points $(Q,r)$ with angular index $n-k$. For every such angular index there are exactly $m$ points with negative Laplacian. The bound \eqref{eq:1.4} ensures enough points, and all categories in this selection are disjoint. Denote the resulting spherical set by $\mathcal{P}^S_{C,\tau}$. It contains the unique global maximum and satisfies
\begin{equation}\label{eq:5.2}
\sum_{P\in\mathcal{P}^S_{C,\tau}}T^{n-\operatorname{ind}_{H_{C,\tau}}(P)}=\Pi(T).
\end{equation}
For completeness, Table~\ref{tab:1} records every critical point, including those of positive Laplacian. The total counts are $4m+6$ in dimension three and $8m+2$ in dimension four. The ordinary full Morse polynomials are
\[
\begin{cases}
1+T^3+(1+T)(2+mT+mT^2), & n=3,\\
1+T^4+m(1+T)(1+T+T^2+T^3), & n=4,
\end{cases}
\]
consistent with the homology of the corresponding spheres.

\begin{table}[htbp]
\centering
\caption{Complete critical-point counts for $H_{C,\tau}$.}\label{tab:1}
\begin{tabular}{ccccc}
\toprule
Dimension & Morse index & $\Delta H<0$ & $\Delta H>0$ & Total\\
\midrule
3 & 0 & 0 & 3 & 3\\
  & 1 & $m$ & 2 & $m+2$\\
  & 2 & $2m$ & 0 & $2m$\\
  & 3 & $m+1$ & 0 & $m+1$\\
\midrule
4 & 0 & 0 & $m+1$ & $m+1$\\
  & 1 & $m$ & $m$ & $2m$\\
  & 2 & $2m$ & 0 & $2m$\\
  & 3 & $2m$ & 0 & $2m$\\
  & 4 & $m+1$ & 0 & $m+1$\\
\bottomrule
\end{tabular}
\end{table}

The omitted negative-Laplacian points contribute exactly
\begin{equation}\label{eq:5.3}
\mathcal{M}_{\operatorname{omit}}(T)=
\begin{cases}
(m+1-c_0)+(2m-c_1)T+(m-c_2)T^2, & n=3,\\
(m+1-c_0)+(2m-c_1)T+(2m-c_2)T^2+(m-c_3)T^3, & n=4.
\end{cases}
\end{equation}
All coefficients are nonnegative. Their addition to $\Pi$ gives \eqref{eq:5.1}, and in particular
\[
\Pi(-1)+\mathcal{M}_{\operatorname{omit}}(-1)=1.
\]
These identities describe coefficient critical-point counts. The four-dimensional compactness proof still depends on the interaction matrices, as verified in \eqref{eq:4.6}.

\subsection{Step 2: Normalization and the Euclidean conclusion}

\noindent

Choose any $C_\nu\to\infty$ with $C_\nu\ge 5$. For each $\nu$, choose $\tau_\nu$ satisfying \eqref{eq:4.9} with $C=C_\nu$; it may also be required that $\tau_\nu<1/\nu$. Define
\begin{equation}\label{eq:5.4}
\widehat{H}_\nu=\frac{H_{C_\nu,\tau_\nu}}{C_\nu}
=1+\frac{t^3+\varepsilon\psi(t)h(\theta)-\tau_\nu t\eta(t)}{C_\nu}.
\end{equation}
For each fixed $k$, the numerator has uniformly bounded $C^k$ norm: $m,h,\varepsilon,\psi,\eta$ are fixed and $0<\tau_\nu<1/4$. Thus $\widehat{H}_\nu\to 1$ in every fixed $C^k(S^n)$. Positive constant rescaling preserves nonsolvability. Indeed, if $L_n v=(H/C)v^p$, then $w=C^{-(n-2)/4}v$ satisfies $L_n w=Hw^p$. It also preserves critical points, indices, and Laplacian signs. We arrange that all critical points become finite under a single fixed stereographic projection. Let
\[
Z=\Big(\frac{\sqrt{3}}{2},0,\ldots,0,\frac{1}{2}\Big)\in S^n
\]
and fix $R\in SO(n+1)$ with $Re_{n+1}=Z$. The point $Z$ lies outside the cutoff belt, and $\partial_t H_{C,\tau}(Z)=3/4>0$ for every coefficient constructed above. It is therefore regular for the entire family. Set
\begin{equation}\label{eq:5.5}
\kappa_\nu(z)=\widehat{H}_\nu(Rz),\qquad
K_\nu(x)=\kappa_\nu(F(x)),\qquad
\mathcal{P}_\nu=F^{-1}\big(R^{-1}\mathcal{P}^S_{C_\nu,\tau_\nu}\big).
\end{equation}
All critical points have finite Euclidean positions, since none is the regular projection point. They have the counts, indices, and Laplacian signs computed above, by \eqref{eq:2.4}. At a selected point, diagonalize the Euclidean Hessian by an orthogonal change of coordinates. Taylor's theorem gives \eqref{eq:1.5}, with the coefficients equal to half the Hessian eigenvalues. Their sum is $\Delta K_\nu(P)/2<0$, and their individual values are nonzero. Smoothness gives the required differentiated remainder bounds. The selected and complete polynomials are \eqref{eq:1.6}. The unique extrema are also finite, and \eqref{eq:4.13} gives
\begin{equation}\label{eq:5.6}
\min_{\mathbb{R}^n}K_\nu=1-\frac{1}{C_\nu},\qquad
\max_{\mathbb{R}^n}K_\nu=1+\frac{1}{C_\nu},\qquad
\frac{\max K_\nu}{\min K_\nu}=\frac{C_\nu+1}{C_\nu-1}.
\end{equation}
Finally, a positive finite-energy solution for $K_\nu$ would yield a positive spherical solution for $\kappa_\nu$ by Section~\ref{sec:2}. Rotation and constant rescaling would then give a positive solution for $H_{C_\nu,\tau_\nu}$, contradicting \eqref{eq:4.8}. This proves Theorem~\ref{thm:1.1}. \hfill$\square$

\section{The full Kazdan--Warner moment condition}\label{sec:6}

\noindent

Let $\mathfrak{c}$ be the finite-dimensional space of conformal Killing fields of the round sphere. Following the terminology of Han--Li \cite{7}, a smooth coefficient $\kappa$ satisfies the full Kazdan--Warner type condition if there exists a smooth function $w>0$ such that
\begin{equation}\label{eq:6.1}
\int_{S^n}(X\kappa)w\,dV_g=0\qquad\text{for every }X\in\mathfrak{c}.
\end{equation}
The weight in this definition is unconstrained by the curvature equation. A positive solution supplies such a weight by taking $w=v^{2n/(n-2)}$, but the converse need not hold. We record directly the finite-dimensional argument needed to verify this condition.

\medskip
\noindent\textit{A positive-density alternative.} Condition \eqref{eq:6.1} is equivalent to
\begin{equation}\label{eq:6.2}
X\kappa\ge 0\text{ on }S^n\ \Longrightarrow\ X\kappa\equiv 0,\qquad X\in\mathfrak{c}.
\end{equation}
In fact, the same assertion holds for any finite-dimensional space $V$ of smooth real functions on a compact Riemannian manifold: a strictly positive smooth density annihilates $V$ if and only if $V$ contains no nonzero nonnegative function. Necessity follows by integration. To prove sufficiency, choose a basis $f_1,\ldots,f_d$ of $V$ and put $f=(f_1,\ldots,f_d)$. The case $d=0$ is immediate. Otherwise every nonzero linear combination of the $f_j$ changes sign, so
\[
\delta:=\min_{|\theta|=1}\max_{z\in S^n}\theta\cdot f(z)>0.
\]
Here positivity follows from the stated sign property and compactness of the unit sphere in $\mathbb{R}^d$. Uniform continuity of $f$ gives a radius $r_0>0$ with the following property: for every unit $\theta$ there is a ball $B_{r_0}(z_\theta)$ on which $\theta\cdot f\ge\delta/2$. Its round volume is bounded below by a constant $b_0>0$ independent of $\theta$. Consequently the smooth convex function
\[
\Psi(a)=\int_{S^n}e^{a\cdot f(z)}\,dV_g,\qquad a\in\mathbb{R}^d,
\]
satisfies $\Psi(a)\ge b_0e^{|a|\delta/2}$ and is coercive. It attains its minimum at some $a^*$. Its Hessian is positive definite, since
\[
D^2\Psi(a)[b,b]=\int_{S^n}(b\cdot f)^2e^{a\cdot f}\,dV_g>0\qquad (b\ne 0).
\]
At the minimum, $D\Psi(a^*)=0$, hence
\begin{equation}\label{eq:6.3}
w(z)=\frac{e^{a^*\cdot f(z)}}{\int_{S^n}e^{a^*\cdot f}\,dV_g}
\quad\text{satisfies}\quad
\int_{S^n}fw\,dV_g=0\qquad(f\in V).
\end{equation}
Taking $V=\{X\kappa:X\in\mathfrak{c}\}$ proves the alternative. Linear dependencies among the conformal fields acting on $\kappa$ are removed by the choice of a basis of $V$.

\medskip
\noindent\textit{Morse geometry rules out a separating field.} For $n\ge 3$, every smooth Morse function with more than two critical points satisfies \eqref{eq:6.1}. To see this, suppose that $X\kappa\ge 0$ and $X\kappa\not\equiv 0$. At a critical point $P$ of $\kappa$, the function $X\kappa$ vanishes and has a minimum. Therefore
\[
0=d(X\kappa)_P(Y)=\operatorname{Hess}_g\kappa(P)(Y,X(P))
\qquad (Y\in T_PS^n).
\]
The Morse condition implies $X(P)=0$. Send a maximum and a minimum of $\kappa$ to the north and south poles by a conformal diffeomorphism, pushing $X$ forward and composing $\kappa$ with the inverse map. These operations preserve the sign assumption and nondegeneracy of the critical points. The standard infinitesimal form of a conformal field is
\[
X(z)=Az+b-(b\cdot z)z,\qquad A^T=-A,\ b\in\mathbb{R}^{n+1}.
\]
Its vanishing at both poles forces $Ae_{n+1}=0$ and $b=ce_{n+1}$. Writing $t=z_{n+1}$, we obtain
\[
X=Az+c\nabla_g t,\qquad Xt=c(1-t^2).
\]
If $c=0$, then $X$ is Killing and divergence free, so $\int X\kappa\,dV_g=0$, contradicting the sign and nontriviality assumptions. If $c\ne 0$, the only zeros of $X$ are the two poles. Every critical point of $\kappa$ must be one of them. This contradicts the assumed number of critical points and proves \eqref{eq:6.2}. The preceding positive-density alternative then gives the required smooth weight.

\medskip
\noindent\textit{Antipodal symmetry and a constant weight.} If $\kappa(-z)=\kappa(z)$, one may take $w\equiv 1$ in \eqref{eq:6.1}. Every conformal Killing field is the sum of a rotation field and a linear combination of $\nabla_g z_j$. For rotations, integration by parts uses their zero divergence; for the remaining fields,
\[
\int_{S^n}\langle\nabla\kappa,\nabla z_j\rangle\,dV_g
=n\int_{S^n}\kappa z_j\,dV_g=0.
\]
Thus no nontrivial $X\kappa$ can have one sign for an even coefficient. This verification imposes no equation on the weight. It is the full necessary moment condition, not a sufficient condition for solvability. The nonsolvable coefficients of Theorem~\ref{thm:1.1} also satisfy \eqref{eq:6.1}, because they are Morse with more than two critical points. The proof of that theorem still uses a Kazdan--Warner obstruction for an auxiliary limiting coefficient. The five-dimensional argument below does not use such a limiting coefficient or the Kazdan--Warner identity in its nonsolvability proof.

\section{A five-dimensional cap and neck obstruction}\label{sec:7}

\noindent

This section proves the nonsolvability assertion in Theorem~\ref{thm:1.2}. The proof has two parts: a direct one-dimensional estimate excludes every radial solution, and Bianchi's symmetry theorem \cite{4}, Theorem 1 excludes a nonradial solution. The candidate solutions in the one-dimensional argument are not assumed even. To make the coefficient completely specified, the cutoff used below can be chosen as
\[
\eta_0(s)=\frac{\vartheta(s)}{\vartheta(s)+\vartheta(1-s)},\qquad
\vartheta(s)=
\begin{cases}
e^{-1/s},& s>0,\\
0,& s\le 0.
\end{cases}
\]
The denominator never vanishes. This is a smooth nondecreasing cutoff from zero to one.

\subsection{The cap initial-value problem and its endpoint estimate}

\noindent

Throughout this section write
\[
a=\frac{3}{2},\qquad p=\frac{7}{3},\qquad q=p+1=\frac{10}{3}.
\]
Let $\eta_0$ be the cutoff just specified, and set
\begin{equation}\label{eq:7.1}
H(r)=\Big(1-\frac{r^2}{2}\Big)\big(1-\eta_0(2r-1)\big),
\qquad
Q_\delta(r)=\delta+(1-\delta)H(r),\quad 0\le\delta\le\frac{1}{2}.
\end{equation}
Here $r\ge 0$. In particular, $H=1-r^2/2$ on $[0,1/2]$, $H>0$ and $H'<0$ on $(0,1)$, and $H=0$ on $[1,\infty)$. Indeed, on $(0,1)$ differentiation gives $H'=-r(1-\eta_0(2r-1))-2(1-r^2/2)\eta_0'(2r-1)<0$. The cutoff is flat at its endpoints, so $H$ is smooth at $r=1$; near zero it is a polynomial in $r^2$. Hence $H(|x|)$ is smooth as a function on $\mathbb{R}^5$.

\begin{lemma}\label{lem:7.1}
For every $A>0$ and $0\le\delta\le 1/2$, the regular radial initial-value problem
\begin{equation}\label{eq:7.2}
U''+\frac{4}{r}U'+Q_\delta(r)U^p=0,\qquad U(0)=A,\quad U'(0)=0
\end{equation}
has a unique positive solution on $[0,1]$, denoted by $U_{A,\delta}$. There exist constants $0<\gamma\le a/2$ and $B=(120/7)^{3/4}$, independent of both $A$ and $\delta$, such that
\begin{align}
\sigma_\delta(A)&:=a+\frac{U'_{A,\delta}(1)}{U_{A,\delta}(1)}\ge -a+\gamma,\label{eq:7.3}\\
0&<U_{A,\delta}(1)\le B.\label{eq:7.4}
\end{align}
In addition, $\sigma_\delta(A)\to a$ both as $A\downarrow 0$ and as $A\to\infty$, uniformly for $0\le\delta\le 1/2$.
\end{lemma}

\begin{proof}
\textit{Step 1: regularity at the origin, positivity, and an energy bound.} The initial-value problem is interpreted at the regular radial origin by the equivalent integral equation
\[
U(r)=A-\int_0^r s^{-4}\int_0^s \xi^4 Q_\delta(\xi)U(\xi)^p\,d\xi\,ds.
\]
On a sufficiently short interval the integral operator is a contraction in the closed sup-norm ball $\|U-A\|_\infty\le A/2$: its Lipschitz constant is bounded by a constant depending on $A$ times $r^2$. It gives $U'(0)=0$ and $U''(0)=-A^p/5$ because $Q_\delta(0)=1$. This supplies local existence, uniqueness, and continuous dependence on $(A,\delta)$; ordinary ODE continuation applies away from $r=0$. While $U$ is positive put $s=\log r$ and $V(s)=e^{as}U(e^s)$. For $s\le 0$, the critical exponent satisfies $a(p-1)=2$, so direct differentiation transforms the equation into
\[
-V''+a^2V=Q_\delta(e^s)V^p.
\]
Define the energy
\[
\mathcal{E}(s)=\frac{1}{2}(V')^2-\frac{a^2}{2}V^2+\frac{Q_\delta(e^s)}{q}V^q.
\]
The equation gives
\begin{equation}\label{eq:7.5}
\mathcal{E}'(s)=\frac{e^sQ_\delta'(e^s)}{q}V^q<0\ \ (s<0),
\qquad
\lim_{s\to-\infty}\mathcal{E}(s)=0.
\end{equation}
The limit follows from $V(s)=Ae^{as}+O(e^{(a+2)s})$ and its differentiated expansion at the regular origin. Thus $\mathcal{E}<0$ for every finite $s\le 0$ on the interval of positivity. If $U$ had its first zero at $r_0\le 1$, the energy there would be $\frac12(V'(\log r_0))^2\ge 0$, a contradiction. Before such a zero,
\[
r^4U'(r)=-\int_0^r \xi^4Q_\delta(\xi)U(\xi)^p\,d\xi\le 0.
\]
Consequently $0<U\le A$, and $|U'(r)|\le A^pr/5$ on $[0,1]$. These bounds rule out any finite-radius breakdown before the first zero or $r=1$. This proves global positivity on the cap, including when $\delta=0$. Dividing the strict energy inequality by $V^2/2$ gives
\begin{equation}\label{eq:7.6}
\Big|\frac{V'}{V}\Big|<a,\qquad
Q_\delta(e^s)V(s)^{p-1}<\frac{qa^2}{2}\quad\text{whenever }Q_\delta(e^s)>0.
\end{equation}
In particular $-a<\sigma_\delta(A)<a$. This pointwise strict inequality by itself does not give a uniform gap from $-a$.

\textit{Step 2: small initial amplitudes.} The preceding integral formula and $0<U\le A$ give
\[
|U'(r)|\le\frac{A^p r}{5},\qquad
0\le A-U(r)\le\frac{A^p r^2}{10}\quad(0\le r\le 1).
\]
As $A\downarrow 0$, these estimates imply $U/A\to 1$ in $C^1([0,1])$, uniformly in $\delta$. In particular $U'(1)/U(1)\to 0$ and hence $\sigma_\delta(A)\to a$ uniformly.

\textit{Step 3: the rescaling for large initial amplitudes.} The large-$A$ limit is essential: it rules out the possibility that solutions of the cap approach the prohibited slope $-a$ by developing arbitrarily high peaks. On $0\le r\le 1/2$ put
\[
c_\delta=\frac{1-\delta}{2}\in[1/4,1/2],\qquad
\lambda=A^{2/3},\qquad
\epsilon=c_\delta\lambda^{-2},\qquad
w(s)=A^{-1}U_{A,\delta}(s/\lambda),\qquad
R=\lambda/2.
\]
The exact equation on the expanding interval $[0,R]$ is
\begin{equation}\label{eq:7.7}
w''+\frac{4}{s}w'+(1-\epsilon s^2)w^p=0,\qquad w(0)=1,\quad w'(0)=0.
\end{equation}
In particular $R\asymp\epsilon^{-1/2}$, with constants uniform in $\delta$. The factor $\lambda^2=A^{p-1}$ cancels the nonlinear amplitude. For $\epsilon=0$ the explicit solution is
\[
W(s)=\Big(1+\frac{s^2}{15}\Big)^{-3/2}.
\]
Direct substitution verifies $W''+4W'/s+W^p=0$ and the initial data. The first correction $\Psi$ solves
\begin{equation}\label{eq:7.8}
\Psi''+\frac{4}{s}\Psi'+pW^{p-1}\Psi=s^2W^p,\qquad \Psi(0)=\Psi'(0)=0.
\end{equation}
We shall prove the uniform approximation $w=W+\epsilon\Psi+O(\epsilon^{4/3})$ on $[0,R]$, rather than only on a fixed bounded interval.

\textit{Step 4: uniform inverse estimate for the radial linear equation.} If $z(0)=z'(0)=0$ and $z''+4z'/s+pW^{p-1}z=f$, integration of $(s^4z')'=s^4(f-pW^{p-1}z)$ and a second integration give
\[
z(s)=\frac{1}{3}\int_0^s t\Big(1-\frac{t^3}{s^3}\Big)
\big(f(t)-pW(t)^{p-1}z(t)\big)\,dt.
\]
Thus, for $0\le s\le R$,
\[
|z(s)|\le\frac{1}{3}\int_0^R t|f(t)|\,dt
+\frac{p}{3}\int_0^s tW(t)^{p-1}|z(t)|\,dt.
\]
Since $W^{p-1}=(1+s^2/15)^{-2}$, $\int_0^\infty tW^{p-1}\,dt=15/2<\infty$. Gronwall's inequality therefore bounds $\sup|z|$ by a fixed constant times $\int_0^R t|f(t)|\,dt$. Moreover,
\[
s|z'(s)|\le s^{-3}\int_0^s t^4\big(|f(t)|+pW(t)^{p-1}|z(t)|\big)\,dt
\le\int_0^s t\big(|f(t)|+pW(t)^{p-1}|z(t)|\big)\,dt.
\]
Combining the bounds proves
\begin{equation}\label{eq:7.9}
\sup_{0\le s\le R}\big(|z(s)|+s|z'(s)|\big)
\le C\int_0^R t|f(t)|\,dt,
\end{equation}
where $C$ does not depend on $R$. With $f=s^2W^p$ the weighted integral over $[0,\infty)$ is finite. This proves that $\Psi$ is bounded on the entire half-line. From
\[
s^4\Psi'(s)=\int_0^s \big(t^6W(t)^p-pt^4W(t)^{p-1}\Psi(t)\big)\,dt
\]
and the decay of $W$, we obtain $\Psi'(s)=O(s^{-3})$ as $s\to\infty$: the first integral is $O(1+\log(2+s))$ and the second is $O(1+s)$. Hence there is a finite limit $\Psi_\infty$ and $\Psi(s)=\Psi_\infty+O(s^{-2})$.

\textit{Step 5: computation and sign of the limiting correction.} The regular scaling solution
\[
Z=W+\frac{2}{3}sW'=\Big(1-\frac{s^2}{15}\Big)\Big(1+\frac{s^2}{15}\Big)^{-5/2}
\]
is in the kernel of the linearized operator: differentiate the constant-coefficient family $AW(A^{2/3}s)$ at $A=1$. Writing the equations in divergence form and subtracting gives
\[
\big[s^4(\Psi'Z-\Psi Z')\big]'=s^6W^pZ.
\]
At zero the boundary term vanishes by the initial conditions and regularity. At infinity, using $Z\sim -15^{3/2}s^{-3}$, $Z'\sim 3\cdot 15^{3/2}s^{-4}$ and the bound on $\Psi'$, its limit is $-3\cdot 15^{3/2}\Psi_\infty$. Therefore
\begin{align*}
-3\cdot 15^{3/2}\Psi_\infty
&=\int_0^\infty s^6W^pZ\,ds\\
&=\int_0^\infty s^6W^q\,ds+\frac{2}{3q}\int_0^\infty s^7(W^q)'\,ds
=-\frac{2}{5}\int_0^\infty s^6W^q\,ds.
\end{align*}
The integration by parts is legitimate because $s^7W^q$ vanishes at zero and at infinity. In the final integral put $s=\sqrt{15}\,t$. The beta integral is $\int_0^\infty t^6(1+t^2)^{-5}\,dt=\frac12 B(7/2,3/2)=\frac{5\pi}{256}$. This yields
\begin{equation}\label{eq:7.10}
\Psi_\infty=\frac{2}{15\cdot 15^{3/2}}\int_0^\infty s^6\Big(1+\frac{s^2}{15}\Big)^{-5}ds
=\frac{75\pi}{128}>0.
\end{equation}

\textit{Step 6: control of the nonlinear remainder up to $R$.} Let $d=w-W$ and $N=(W+d)^p-W^p-pW^{p-1}d$. Since $p>2$ and $W+d=w>0$, Taylor's inequality gives
\[
|N|\le C\big(W^{p-2}|d|^2+|d|^p\big),
\qquad
|w^p-W^p|\le C\big(W^{p-1}|d|+|d|^p\big).
\]
Subtracting the equation for $W$ from \eqref{eq:7.7} gives
\[
d''+\frac{4}{s}d'+pW^{p-1}d
=\epsilon s^2W^p+\epsilon s^2(w^p-W^p)-N,\qquad d(0)=d'(0)=0.
\]
Suppose first that $|d|\le M\epsilon$ on $[0,R_1]$, where $R_1\le R$ and $M$ is a fixed positive constant. The weighted $L^1$ norm of $\mathcal{R}=\epsilon s^2(w^p-W^p)-N$ is bounded by
\begin{align*}
\int_0^{R_1}s|\mathcal{R}|\,ds
&\le CM\Big[\epsilon^2\int_0^R s^3W^{p-1}\,ds
+\epsilon^{p+1}R^4+\epsilon^2\int_0^R sW^{p-2}\,ds+\epsilon^pR^2\Big]\\
&\le CM\big[\epsilon^2\log(2+R)+\epsilon^{p+1}R^4+\epsilon^2(1+R)+\epsilon^pR^2\big]\\
&\le C'M\epsilon^{4/3}.
\end{align*}
Here $W^{p-1}=O(s^{-4})$, $W^{p-2}=O(s^{-1})$ for $s\ge 1$, and $R\le C\epsilon^{-1/2}$. In particular $\epsilon^{p+1}R^4$ and $\epsilon^pR^2$ are both $O(\epsilon^{p-1})=O(\epsilon^{4/3})$, while the other two terms are smaller. The weighted norm of $\epsilon s^2W^p$ is at most $C\epsilon$. By \eqref{eq:7.9}, on $[0,R_1]$ we have $\sup|d|\le C_0\epsilon+C''M\epsilon^{4/3}$, where $C_0$ is independent of $M$ and $\delta$. Choose $M>2C_0$ and then $\epsilon_0>0$ so that $C''M\epsilon^{1/3}<M/2$ for $0<\epsilon<\epsilon_0$. The resulting strict bound excludes a first point where $|d|=M\epsilon$. Since $d(0)=0$, the estimate holds on the full interval $[0,R]$. The function $d-\epsilon\Psi$ now solves the same linear equation with zero initial data and right-hand side $\mathcal{R}$. A second application of \eqref{eq:7.9} proves
\begin{equation}\label{eq:7.11}
\sup_{0\le s\le R}\Big(|w-W-\epsilon\Psi|+s|w'-W'-\epsilon\Psi'|\Big)
=O(\epsilon^{4/3}).
\end{equation}
All constants are uniform in $\delta\in[0,1/2]$; in particular this is a bound on an expanding interval, not a fixed-radius Taylor expansion in the rescaled variable.

\textit{Step 7: passage to the physical endpoint $r=1$.} Fix $r\in(0,1/2]$. At $s=\lambda r$, uniformly for $r$ in compact subintervals of $(0,1/2]$, we have $|W(s)|+s|W'(s)|=O(\epsilon^{3/2})$, $|\Psi(s)-\Psi_\infty|+s|\Psi'(s)|=O(\epsilon)$. Consequently, \eqref{eq:7.11} implies $w(\lambda r)=\epsilon\Psi_\infty+O(\epsilon^{4/3})$ and $\lambda r w'(\lambda r)=O(\epsilon^{4/3})$. Since $A\epsilon=c_\delta A^{-1/3}$ and $U'(r)=A\lambda w'(\lambda r)$, we obtain
\begin{equation}\label{eq:7.12}
U_{A,\delta}(r)=c_\delta\frac{75\pi}{128}A^{-1/3}(1+o(1)),
\qquad
\frac{rU'_{A,\delta}(r)}{U_{A,\delta}(r)}\longrightarrow 0.
\end{equation}
The estimates are uniform in $\delta$. Crucially, $c_\delta\Psi_\infty$ is bounded below by a strictly positive constant, so division by $U_{A,\delta}(r)$ is justified. At $r_0=1/2$, in particular, $U(r_0)=O(A^{-1/3})$ and $U'(r_0)=o(A^{-1/3})$. For $r_0\le r\le 1$, monotonicity gives $U(r)\le U(r_0)$, and
\[
r^4U'(r)=r_0^4U'(r_0)-\int_{r_0}^r t^4Q_\delta(t)U(t)^p\,dt.
\]
The integral is $O(A^{-p/3})=o(A^{-1/3})$, since $p>1$. As $r^{-4}\le 16$, this yields $\sup_{[r_0,1]}|U'|=o(A^{-1/3})$. Integrating once more, $U(1)=U(r_0)+o(A^{-1/3})$ and $U'(1)/U(1)\to 0$, uniformly in $\delta$. Thus $\sigma_\delta(A)\to a$ as $A\to\infty$.

\textit{Step 8: the uniform gap and amplitude.} By Steps 2 and 7, choose $0<A_0<A_1<\infty$ so that $\sigma_\delta(A)\ge 0$ whenever $A\le A_0$ or $A\ge A_1$, uniformly for $0\le\delta\le 1/2$. On the compact rectangle $[A_0,A_1]\times[0,1/2]$, continuous dependence and positivity of $U(1)$ make $\sigma_\delta(A)$ continuous. By Step 1, $\sigma_\delta(A)+a>0$ everywhere on this rectangle. Its minimum $\gamma_0$ is therefore strictly positive. Choose $\gamma=\min\{a/2,\gamma_0\}$. This proves \eqref{eq:7.3} for all $A>0$. No numerical lower bound on $\gamma$ is needed. For the amplitude, at $r=1/2$ we have $Q_\delta\ge 7/8$. The second inequality of \eqref{eq:7.6} gives
\[
V(-\log 2)^{4/3}<\frac{qa^2}{2(7/8)}=\frac{30}{7}.
\]
The first inequality, integrated over $[-\log 2,0]$, gives $V(0)\le 2^{a}V(-\log 2)$. Since $a(4/3)=2$, $U(1)^{4/3}=V(0)^{4/3}\le 4(30/7)=120/7$. This proves \eqref{eq:7.4} and completes the lemma.
\end{proof}

\subsection{A precise nonmatching lemma for the middle interval}

\noindent

Define the smooth even coefficient on the cylinder
\begin{equation}\label{eq:7.13}
k_{T,\delta}(t)=\delta+(1-\delta)H(e^{T-|t|}),\qquad T>0,\quad 0<\delta\le 1/2.
\end{equation}
It equals $\delta$ on the entire interval $[-T,T]$, decreases on $(-\infty,-T)$ and increases on $(T,\infty)$. Its two ends are rescaled copies of the cap considered above. The term ``long neck'' refers precisely to this interval of length $2T$ with small constant coefficient; it is not an appeal to a separate compactness theorem.

\begin{lemma}\label{lem:7.2}
Let $\gamma,B$ be the constants in Lemma~\ref{lem:7.1} and let $b=a-\gamma/2$. Assume that
\begin{align}
0<\delta&\le\min\Big\{\frac{1}{2},\frac{a^2-b^2}{B^{4/3}e^{2T}}\Big\}
=\min\Big\{\frac{1}{2},\frac{7}{120}(a^2-b^2)e^{-2T}\Big\},\label{eq:7.14}\\
T&>\frac{1}{b}\operatorname{arctanh}\frac{a-\gamma}{b}
=\frac{1}{2b}\log\frac{4a-3\gamma}{\gamma}.\label{eq:7.15}
\end{align}
Then there is no positive $C^2$ solution $v:\mathbb{R}\to(0,\infty)$ of
\begin{equation}\label{eq:7.16}
-v''+a^2v=k_{T,\delta}(t)v^p
\end{equation}
with $v(t)\sim A_-e^{at}$ as $t\to-\infty$ and $v(t)\sim A_+e^{-at}$ as $t\to\infty$, where $A_\pm>0$ and the corresponding differentiated asymptotics. We also assume that the functions $r^{-a}v(\log r-T)$ and $r^{-a}v(T-\log r)$ extend as positive $C^2$ radial functions at $r=0$. This last hypothesis is automatic for a smooth positive spherical solution, as shown below.
\end{lemma}

\begin{proof}
Suppose such a solution exists. On the left and right respectively introduce the cap functions
\[
U_L(r)=r^{-a}v(\log r-T),\qquad
U_R(r)=r^{-a}v(T-\log r),\qquad 0<r\le 1.
\]
Indeed, on the left $e^{T-|\log r-T|}=r$, and on the right $e^{T-|T-\log r|}=r$. Differentiation, using $a(p-1)=2$, shows that both solve \eqref{eq:7.2}, with initial values $A_L=A_-e^{-aT}$ and $A_R=A_+e^{-aT}$, respectively, and zero first radial derivatives at zero. The endpoint relations are
\[
\frac{v'(-T)}{v(-T)}=a+\frac{U_L'(1)}{U_L(1)},
\qquad
\frac{v'(T)}{v(T)}=-a-\frac{U_R'(1)}{U_R(1)}.
\]
Thus Lemma~\ref{lem:7.1}, applied separately to the two amplitudes, gives for $z=v'/v$
\begin{equation}\label{eq:7.17}
z(-T)\ge -a+\gamma,\qquad z(T)\le a-\gamma,\qquad
0<v(-T),v(T)\le B.
\end{equation}
No equality between $A_L$ and $A_R$ has been used. Next define the cylindrical energy $\mathcal{E}(t)=\frac12(v')^2-\frac{a^2}{2}v^2+\frac{k_{T,\delta}(t)}{q}v^q$. It tends to zero at both infinite ends and satisfies $\mathcal{E}'=k'_{T,\delta}v^q/q$. On $(-\infty,-T)$ the derivative is strictly negative, so $\mathcal{E}(-T)<0$. Because $k$ is constant in the neck, the energy is equal to this strictly negative number throughout $[-T,T]$. Equivalently, the reflected right cap has the same sign of energy. Dividing by $v^2/2$ yields $|z(t)|<a$ on the neck. Integrate the logarithmic derivative separately from $-T$ and from $T$:
\[
v(t)\le Be^{a(t+T)},\qquad v(t)\le Be^{a(T-t)}.
\]
Taking the smaller bound proves
\begin{equation}\label{eq:7.18}
v(t)\le Be^{a(T-|t|)}\le Be^{aT},\qquad -T\le t\le T.
\end{equation}
Since $a(p-1)=2$, the smallness condition \eqref{eq:7.14} ensures $\delta v(t)^{p-1}\le\delta B^{4/3}e^{2T}\le a^2-b^2$. On the same interval the original equation for $v$ gives the Riccati differential inequality
\[
z'=\frac{v''}{v}-z^2=a^2-z^2-\delta v^{p-1}\ge b^2-z^2.
\]
Let $c=\operatorname{arctanh}((a-\gamma)/b)>0$; this is finite because $0<a-\gamma<b$. The explicit comparison function
\[
y(t)=b\tanh\big(b(t+T)-c\big)
\]
satisfies $y'=b^2-y^2$ and $y(-T)=-a+\gamma\le z(-T)$. For completeness, $d=z-y$ satisfies $d'\ge -(z+y)d$. Multiplication by $\exp\big(\int_{-T}^t(z(s)+y(s))\,ds\big)>0$ and integration show $d(t)\ge 0$ on the entire interval. Therefore
\[
z(T)\ge y(T)=b\tanh(2bT-c)>b\tanh(c)=a-\gamma,
\]
where the strict inequality follows from $T>c/b$ and the strict monotonicity of $\tanh$. This contradicts \eqref{eq:7.17}.
\end{proof}

For the specific choice $\delta_T=e^{-4T}$, the hypotheses of Lemma~\ref{lem:7.2} hold whenever
\begin{equation}\label{eq:7.19}
T>\max\Big\{\frac{\log 2}{4},\ \frac{1}{2}\log\frac{120}{7(a^2-b^2)},\
\frac{1}{2b}\log\frac{4a-3\gamma}{\gamma}\Big\}.
\end{equation}
In fact the second bound implies $e^{-2T}<(7/120)(a^2-b^2)$, hence $e^{-4T}<(7/120)(a^2-b^2)e^{-2T}$. The bound is finite because $0<\gamma\le a/2$. This parameter choice is made once and for all before considering a putative solution; it is independent of either pole amplitude. The constant $\gamma$ was obtained by compactness of a finite-dimensional parameter rectangle, so \eqref{eq:7.19} is a sufficient threshold in terms of $\gamma$, not a claimed numerical estimate for $T$.

\subsection{The spherical coefficient and the exclusion of all solutions}

\noindent

Fix $T$ satisfying \eqref{eq:7.19}, let $\theta$ denote the spherical distance from the pole $P$, and put
\begin{equation}\label{eq:7.20}
\kappa_T(\theta)=k_{T,\delta_T}\Big(\log\cot\frac{\theta}{2}\Big),
\qquad \delta_T=e^{-4T}.
\end{equation}
The values at the poles are understood by continuity. Because $k_{T,\delta_T}$ is even and $\cot((\pi-\theta)/2)=\tan(\theta/2)$, $\kappa_T$ is antipodally even. It is positive and smooth: near either pole the coefficient is a smooth polynomial in $\tan^2(\theta/2)$ (with the distance to that pole used for $\theta$), and near the middle band the cutoff is smooth and constant. Its range is $[\delta_T,1]$ and its only global maxima are the two poles. Since $\tan^2(\theta/2)=\theta^2/4+O(\theta^4)$, the expansion in normal coordinates at either pole is
\begin{equation}\label{eq:7.21}
\kappa_T(\exp_P y)=1-\frac{(1-\delta_T)e^{2T}}{8}|y|^2+O(|y|^4).
\end{equation}
Both Hessians are negative definite, of index five.

\begin{lemma}[Full, not only radial, nonsolvability]\label{lem:7.3}
For every $T$ satisfying \eqref{eq:7.19}, the equation $L_5w=\kappa_T w^{7/3}$ on $S^5$ has no positive solution, and its stereographic pullback has no positive finite-energy solution.
\end{lemma}

\begin{proof}
Assume that a positive spherical solution $w$ exists. By elliptic regularity it is smooth. Use a stereographic chart from $P$, after rotating $P$ to the north pole. With $r=|x|$ the chart satisfies $r=\cot(\theta/2)$; hence the coefficient pulled back to this chart is
\[
\widetilde{K}_{T,\delta_T}(r)=\delta_T+(1-\delta_T)H\big(e^T\min\{r,r^{-1}\}\big).
\]
It is radial, positive, nonconstant, continuous at zero, and smooth. It is nonincreasing for $0<r\le 1$ and nondecreasing for $r\ge 1$; non-strict monotonicity is essential because it is constant on $[e^{-T},e^T]$. The conformal transformation \eqref{eq:2.3} gives $u(x)=(2/(1+r^2))^{3/2}w(F(x))$, a smooth positive solution of $-\Delta u=\widetilde{K}_{T,\delta_T}u^{7/3}$. Boundedness of $w$ on the sphere gives $u=O(r^{-3})$ as $r\to\infty$. We now use exactly the symmetry theorem of Bianchi \cite{4}, Theorem 1: for a positive continuous radial coefficient, nonincreasing before some radius and nondecreasing after it, every positive $C^2$ solution of the critical equation with $O(r^{2-n})$ decay is radial. The choice of radius here is $1$; all hypotheses have just been checked. In particular no symmetry of $u$ has been inferred solely from the evenness of $\kappa_T$. For the resulting radial $u(r)$, put $v(t)=e^{at}u(e^t)$, $t=\log r$. Directly,
\[
u_r=r^{-a-1}(v'-av),\qquad
u_{rr}+\frac{4}{r}u_r=r^{-a-2}(v''-a^2v),
\]
so the Euclidean equation, using $ap=a+2$, is exactly \eqref{eq:7.16}. Smooth radial regularity at zero gives $u(r)=u(0)+O(r^2)$ and $u_r=O(r)$; thus $v(t)=u(0)e^{at}+O(e^{(a+2)t})$ and $v'(t)=au(0)e^{at}+O(e^{(a+2)t})$ at $-\infty$. At the other pole the Kelvin transform $\widehat{u}(r)=r^{-3}u(1/r)$ extends smoothly, radially and positively across zero by the spherical representation. It satisfies $\widehat{u}(r)=\widehat{u}(0)+O(r^2)$ and $\widehat{u}_r=O(r)$. It follows that $v(t)=\widehat{u}(0)e^{-at}+O(e^{-(a+2)t})$ and $v'(t)=-a\widehat{u}(0)e^{-at}+O(e^{-(a+2)t})$ at $+\infty$. The left and reflected right cap functions are regular at zero (they are dilations of $u$ and $\widehat{u}$). Thus all the hypotheses of Lemma~\ref{lem:7.2} hold. Its contradiction excludes $w$. Conversely, any positive $D^{1,2}$ Euclidean solution for a stereographic pullback of $\kappa_T$ would extend across the missing point to a positive spherical solution by Section~\ref{sec:2}. It is therefore excluded as well.
\end{proof}

The nonexistence proof is complete at this stage and does not use any Kazdan--Warner moment condition. Separately, antipodal evenness implies \eqref{eq:1.7} for $\kappa_T$ with $w\equiv 1$, as shown in Section~\ref{sec:6}. For an expression with both selected points finite in $\mathbb{R}^5$, rotate the polar axis to $z_1$ and project from $e_6$. Write
\[
h(x)=\frac{2x_1}{1+|x|^2},\qquad
r_T(x)=e^T\sqrt{\frac{1-|h(x)|}{1+|h(x)|}}.
\]
Then the nonsolvable Euclidean coefficient is
\begin{equation}\label{eq:7.22}
K_T^-(x)=e^{-4T}+(1-e^{-4T})H\big(r_T(x)\big),\qquad x\in\mathbb{R}^5.
\end{equation}
The apparent absolute-value and square-root singularities do not affect smoothness: near $h=0$ the coefficient is constant, and near $|h|=1$ the profile $H$ is a polynomial in its squared argument. Its two global maxima are $P_\pm=\pm e_1$, and
\[
K_T^-(P_\pm+y)=1-\frac{(1-e^{-4T})e^{2T}}{8}|y|^2+O(|y|^3).
\]
The spherical factor of the stereographic metric equals one at these two points, which also verifies the Hessian coefficient directly. The common KW density becomes explicitly
\[
W_0(x)=\Big(\frac{2}{1+|x|^2}\Big)^5>0.
\]
If $Y$ corresponds to a spherical conformal Killing field, the change of variables gives
\[
\int_{\mathbb{R}^5}Y(K_T^-)W_0\,dx=0.
\]
The coefficient is constant near the projection pole, so the integral also converges directly in Euclidean coordinates.

\section{Solvable completion with the same range and selected germs}\label{sec:8}

\noindent

We use a classical symmetric minimization argument to preserve both the complete local germs at any prescribed finite set of points and the full range of the coefficient. The compactness threshold below is the usual two-point concentration threshold for the antipodal action. Its proof is included to account explicitly for both a nonzero weak limit and possible concentration.

\medskip
\noindent\textit{The classical antipodal minimization criterion.} Let $\kappa>0$ be smooth and antipodally even on $S^5$. Write
\[
q=\frac{10}{3},\qquad s=\frac{2}{q}=\frac{3}{5},\qquad
S_5=\frac{15}{4}|S^5|^{2/5},\qquad
M=\max_{S^5}\kappa,\qquad
\bar\kappa=\frac{1}{|S^5|}\int_{S^5}\kappa\,dV_g.
\]
The normalizations are
\[
E(v)=\int_{S^5}\Big(|\nabla v|^2+\frac{15}{4}v^2\Big)dV_g,\qquad
B_\kappa(v)=\int_{S^5}\kappa|v|^q\,dV_g,\qquad
J_\kappa(v)=\frac{E(v)}{B_\kappa(v)^s}.
\]

\begin{lemma}\label{lem:8.1}
If
\begin{equation}\label{eq:8.1}
\bar\kappa>2^{-2/3}M,
\end{equation}
then $L_5u=\kappa u^{7/3}$ has a positive smooth antipodally even solution. More generally, the same conclusion holds whenever
\begin{equation}\label{eq:8.2}
\lambda_\kappa:=\inf_{\substack{v\in H^1(S^5)\setminus\{0\}\\ v(-z)=v(z)}}J_\kappa(v)
<\Lambda_\kappa:=2^{2/5}S_5M^{-3/5}.
\end{equation}
\end{lemma}

The sharp Sobolev inequality used here is the spherical form of \cite{16}. The concentration-measure decomposition in the following proof is the classical limiting-case principle of Lions \cite{13}; the pairwise estimate is the consequence of antipodal symmetry that is needed in this application.

\begin{proof}[Proof of Lemma~\ref{lem:8.1}]
Choose an even minimizing sequence $v_j\ge 0$ normalized by $B_\kappa(v_j)=1$. Taking absolute values does not change the quotient, so this sequence also minimizes over the full even subspace. The sharp Sobolev inequality gives
\[
0<S_5M^{-s}\le\lambda_\kappa,\qquad E(v_j)\longrightarrow\lambda_\kappa.
\]
After taking a subsequence, $v_j\rightharpoonup v$ in $H^1$, $v_j\to v$ in $L^2$ and almost everywhere, and $v$ is nonnegative and even. The concentration-measure decomposition gives a countable set of points $P_i$, numbers $\nu_i>0$, and energy masses $\mu_i\ge S_5\nu_i^s$ such that
\begin{align}
|v_j|^qdV_g&\rightharpoonup |v|^qdV_g+\sum_i\nu_i\delta_{P_i},\label{eq:8.3}\\
\lambda_\kappa&\ge E(v)+\sum_i\mu_i.\label{eq:8.4}
\end{align}
Any additional diffuse energy defect is nonnegative and is harmless in the second inequality. The $L^q$ defect in the first line is purely atomic. Put
\[
\theta=B_\kappa(v),\qquad b_i=\kappa(P_i)\nu_i.
\]
Since $\kappa$ is continuous and $B_\kappa(v_j)=1$,
\begin{equation}\label{eq:8.5}
\theta+\sum_i b_i=1.
\end{equation}
Evenness pairs every atom at $P$ with an atom of the same mass at $-P$; no point of the sphere is fixed by the antipodal map. Because $\kappa$ is even, the weighted masses $b_i$ also occur in equal pairs. If $d_\ell$ is the total weighted mass of the $\ell$th pair, then
\begin{align*}
\sum_i\mu_i&\ge S_5M^{-s}\sum_i b_i^s
=2^{1-s}S_5M^{-s}\sum_\ell d_\ell^s\\
&\ge 2^{1-s}S_5M^{-s}\Big(\sum_\ell d_\ell\Big)^s
=\Lambda_\kappa(1-\theta)^s.
\end{align*}
The last inequality follows from $0<s<1$ and remains valid for countably many pairs by monotone convergence. On the other hand, $v$ belongs to the even subspace, so $E(v)\ge\lambda_\kappa\theta^s$, with the same statement understood as $0\ge 0$ if $v=0$. Combining these inequalities yields
\begin{equation}\label{eq:8.6}
\lambda_\kappa\ge\lambda_\kappa\theta^s+\Lambda_\kappa(1-\theta)^s.
\end{equation}
If $\theta=0$, this contradicts $\lambda_\kappa<\Lambda_\kappa$. If $0<\theta<1$, it contradicts $\theta^s+(1-\theta)^s>1$ and $\Lambda_\kappa>\lambda_\kappa>0$. Consequently $\theta=1$. Weak lower semicontinuity and the definition of $\lambda_\kappa$ now give
\[
E(v)=\lambda_\kappa,\qquad B_\kappa(v)=1,
\]
so the infimum is attained and $v_j\to v$ strongly in $H^1$. Differentiation in every even direction gives
\[
L_5v=\lambda_\kappa\kappa v^{7/3}
\]
weakly against even test functions. For an arbitrary test function $\phi$, use its even part $\phi_{\rm ev}(z)=(\phi(z)+\phi(-z))/2$; both sides of the weak equation pair identically with $\phi$ and $\phi_{\rm ev}$. Thus this is the unrestricted weak equation. Critical elliptic regularity, for example the Br\'ezis--Kato bootstrap \cite{5}, followed by the strong maximum principle gives a smooth positive solution. The rescaling $u=\lambda_\kappa^{3/4}v$ gives $L_5u=\kappa u^{7/3}$. Finally, the constant function gives
\[
\lambda_\kappa\le J_\kappa(1)=S_5\bar\kappa^{-3/5}.
\]
Condition \eqref{eq:8.1} makes this quantity strictly smaller than $2^{2/5}S_5M^{-3/5}$, proving the first assertion.
\end{proof}

The following lemma provides the existence result for the prescribed local Morse scalar curvature function.

\begin{lemma}\label{lem:8.2}
Let $\kappa_-\in C^\infty(S^5)$ be positive and antipodally even, with
\[
\min\kappa_-=m\in(0,1),\qquad \max\kappa_-=1,\qquad \{\kappa_-=1\}=\{P,-P\}.
\]
For every finite set $F\subset S^5$, there is a positive smooth even coefficient $\kappa_+$ such that
\begin{enumerate}
\item[(1)] $\kappa_+=\kappa_-$ on an open neighborhood of $F\cup\{P,-P\}$;
\item[(2)] $\min\kappa_+=m$, $\max\kappa_+=1$, and $\{\kappa_+=1\}=\{P,-P\}$;
\item[(3)] $L_5u=\kappa_+u^{7/3}$ has a positive smooth even solution.
\end{enumerate}
In particular, the two coefficients have the same range and the same complete local germs at all the specified points. The neighborhoods of agreement may be chosen small; their sizes are not prescribed in advance.
\end{lemma}

\begin{proof}[Proof of Lemma~\ref{lem:8.2}]
Choose a minimum point $Q$ of $\kappa_-$ and enlarge the specified set to the finite antipodally invariant set $A=F\cup(-F)\cup\{P,-P,Q,-Q\}$. For arbitrarily small $\rho>0$, choose a smooth even cutoff $0\le\chi_\rho\le 1$ that is one on an open neighborhood of $A$ and whose support has volume tending to zero as $\rho\to 0$. One explicit construction is to take, at each point $R\in A$, the same radial cutoff $\zeta_{\rho,R}$, equal to one on $B_\rho(R)$ and zero outside $B_{2\rho}(R)$, and set
\[
\chi_\rho=1-\prod_{R\in A}(1-\zeta_{\rho,R}).
\]
Antipodal symmetry follows by permuting the factors. The support has volume at most $C\,\#A\,\rho^5$; overlapping balls cause no difficulty. Choose $0<\eta<1-m$ and define
\begin{equation}\label{eq:8.7}
\kappa_+=(1-\chi_\rho)(1-\eta)+\chi_\rho\kappa_-.
\end{equation}
This is a convex combination of numbers in $[m,1]$, with the constant $1-\eta$ strictly between $m$ and $1$. It is smooth and even and agrees with $\kappa_-$ wherever $\chi_\rho=1$. In particular it attains $m$ at $Q$ and $-Q$, and one at $P$ and $-P$. Conversely, if $\kappa_+(z)=1$, the strict inequality $1-\eta<1$ forces $\chi_\rho(z)=1$ and $\kappa_-(z)=1$. Thus the global maximizers remain exactly $P,-P$ and the full range remains $[m,1]$. It remains to choose the parameters to obtain a solution. From \eqref{eq:8.7},
\begin{equation}\label{eq:8.8}
1-\frac{1}{|S^5|}\int_{S^5}\kappa_+\,dV_g
=\frac{1}{|S^5|}\int_{S^5}\big[\eta(1-\chi_\rho)+(1-\kappa_-)\chi_\rho\big]\,dV_g
\le\eta+\frac{1-m}{|S^5|}|\operatorname{supp}\chi_\rho|.
\end{equation}
First choose $\eta>0$ and then $\rho>0$ sufficiently small that the last expression is less than $1-2^{-2/3}$. Thus $\kappa_+>2^{-2/3}\max\kappa_+$, and the classical minimization argument above produces the required positive even solution.
\end{proof}

\begin{proof}[Proof of Theorem~\ref{thm:1.2}]
We verify all assertions in the order of construction. The analytic estimates of Section~\ref{sec:7} are invoked as explicit lemmas below; in particular the nonsolvability claim is not deduced from the geometric shape of the coefficient alone.

\textit{Step 1: choose the fixed nonsolvable coefficient.} Let $\gamma$ be the uniform constant in Lemma~\ref{lem:7.1}, put $b=a-\gamma/2$ with $a=3/2$, and choose $T$ satisfying \eqref{eq:7.19}. Set $\kappa_-=\kappa_T$ by \eqref{eq:7.20} and $m=\delta_T=e^{-4T}$. This gives a positive smooth even coefficient. Its range is $[m,1]$, and its only maximizers are $P,-P$. By \eqref{eq:7.21}, its local quadratic coefficient is $b_T=(1-m)e^{2T}/8>0$ (this is distinct from the Riccati parameter $b$). We spell out how the cap estimates give the nonsolvability conclusion. If a positive spherical solution existed, the conformal transfer and Bianchi's symmetry theorem, with the hypotheses verified in Lemma~\ref{lem:7.3}, would produce a radial Euclidean solution and then a positive two-ended function $v$ solving \eqref{eq:7.16}. The left cap $r^{-a}v(\log r-T)$ and the reflected right cap $r^{-a}v(T-\log r)$ satisfy \eqref{eq:7.2} with possibly different positive initial amplitudes. Lemma~\ref{lem:7.1} gives
\[
\frac{v'(-T)}{v(-T)}\ge -a+\gamma,\qquad
\frac{v'(T)}{v(T)}\le a-\gamma,\qquad
v(\pm T)\le B.
\]
The energy identity gives $|v'/v|<a$ on $[-T,T]$, whence $v\le Be^{aT}$. As $\delta_T=e^{-4T}$ and $T$ satisfies \eqref{eq:7.19}, $\delta_T v^{4/3}\le B^{4/3}e^{-2T}<a^2-b^2$. Writing $z=v'/v$ gives $z'\ge b^2-z^2$ on $[-T,T]$. Lemma~\ref{lem:7.2} proves, by comparison with the explicit solution of this scalar Riccati equation, that
\[
z(T)\ge b\tanh\Big(2bT-\operatorname{arctanh}\frac{a-\gamma}{b}\Big)>a-\gamma.
\]
This contradicts the right-cap bound. Thus $\kappa_-$ is nonsolvable. The argument includes all positive solutions, not just even or a priori radial ones, and its estimates are independent of their pole values.

\textit{Step 2: construct the solvable coefficient without changing the prescribed germs or the range.} After $\kappa_-$ has been fixed, let $F$ be any prescribed finite set. Choose a minimum point $Q$ of $\kappa_-$, and take the even cutoff $\chi_\rho$ from Lemma~\ref{lem:8.2}, equal to one near the finite set $F\cup(-F)\cup\{P,-P,Q,-Q\}$ and supported on a set of arbitrarily small volume. Let $\omega_5=|S^5|$, $d_0=1-2^{-2/3}>0$. Choose
\[
0<\eta<\min\{1-m,d_0/2\},\qquad
\frac{1-m}{\omega_5}|\operatorname{supp}\chi_\rho|<d_0/2,
\]
and define $\kappa_+=(1-\chi_\rho)(1-\eta)+\chi_\rho\kappa_-$. By the convex-combination argument in the completion lemma, the range is exactly $[m,1]$: the minima at $Q,-Q$ and maxima at $P,-P$ are preserved, and no value exceeds $1$ or is below $m$. The strict inequality $1-\eta<1$ implies that no new global maximizer appears. On the open set where $\chi_\rho=1$ the two coefficient functions agree identically, not only to a fixed Taylor order. The estimate \eqref{eq:8.8} gives $1-\bar\kappa_+<d_0$, so $\kappa_+>2^{-2/3}\max\kappa_+$. Consequently the constant trial function lies strictly below the two-point concentration threshold:
\[
\lambda_{\kappa_+}\le J_{\kappa_+}(1)=S_5\bar\kappa_+^{-3/5}<2^{2/5}S_5.
\]
The even minimization proof preceding Lemma~\ref{lem:8.2} shows that the infimum is attained: indeed the defect inequality \eqref{eq:8.6} forces all weighted mass into the weak limit. Averaging arbitrary test functions under the antipodal map proves the full Euler--Lagrange equation, and elliptic regularity and the rescaling by $\lambda_{\kappa_+}^{3/4}$ yield a smooth positive solution of $L_5u=\kappa_+u^{7/3}$. This proves the asserted opposite solvability.

\textit{Step 3: local indices and the common moment density.} The full germs at the two maxima coincide, including the expansion $1-b_T|y|^2+O(|y|^4)$. Their Hessians are $-2b_T I_5$ in orthonormal normal coordinates, so each contributes $t^{5-5}=1$ to the selected polynomial; the polynomial is $2$ for both coefficients. Equality on neighborhoods of all other prescribed points is already part of Step 2. Both coefficients are even. For a rotation field $X$, $\operatorname{div}_gX=0$ implies $\int X\kappa_\pm=0$ by integration by parts. For the gradient of any coordinate function $z_j$, use $\Delta_gz_j=-5z_j$ and oddness of $\kappa_\pm z_j$ to get
\[
\int_{S^5}\langle\nabla\kappa_\pm,\nabla z_j\rangle\,dV_g
=5\int_{S^5}\kappa_\pm z_j\,dV_g=0.
\]
Every spherical conformal Killing field is a linear combination of these fields, so the same smooth positive density $1$ satisfies all moments for both. This is a verification of compatibility, not the nonexistence argument in Step 1.

\textit{Step 4: finite-energy formulation.} Choose the support of $\chi_\rho$ to have volume strictly less than $\omega_5$ and take a projection point outside this support, hence outside all the specified neighborhoods. Then every specified point is finite in the Euclidean chart. The conformal correspondence of Section~\ref{sec:2} is valid in both directions on the finite-energy class, so it transfers solvability of $\kappa_+$ and nonsolvability of $\kappa_-$, including the same germs at the finite selected points. It preserves the coefficient values, and all global extrema are attained at points in the chart. It preserves the Hessian indices and signs of Laplacians at critical points as well. This establishes (i)--(v) and completes the proof.
\end{proof}

 \vskip 1cm
\noindent {\bf Acknowledgements}\\

The project is supported by  the
National Natural Science Foundation of China (Grant Nos. 12371119).

 \vskip 1cm
\noindent {\bf Generative AI disclosure}\\

The authors initiated this research and led it throughout its
development. Generative artificial intelligence assisted with literature searches and reference checks,
the development and review of mathematical arguments, language editing, and LATEX type
setting. The authors take full responsibility for the manuscript’s accuracy and integrity,
including its mathematical statements and proofs.

\end{document}